\documentclass{amsart}

\usepackage{a4wide,amsmath,amssymb}
\usepackage[toc,page]{appendix}
\usepackage{hyperref}

\usepackage{url}

\usepackage{mathtools}

\usepackage{xcolor}

\newtheorem{thm}{Theorem}[section]
\newtheorem{lemma}[thm]{Lemma}
\newtheorem{prop}[thm]{Proposition}
\newtheorem{cor}[thm]{Corollary}
\theoremstyle{remark}
\newtheorem{rem}[thm]{Remark}

\theoremstyle{definition}

\newtheoremstyle{Claim}{}{}{\itshape}{}{\itshape\bfseries}{:}{ }{#1}
\theoremstyle{Claim}

\newcommand{\R}{\mathbb{R}}

\newcommand{\eps}{\varepsilon}

\makeatletter
\@namedef{subjclassname@2020}{\textup{2020} Mathematics Subject Classification}
\makeatother

\theoremstyle{plain}

\begin{document}

\title[]{
Nonlocal Liouville theorems through the lens of maximum principles and $L^p$ contractivity, via parabolic regularizing effects}

\author{Gianmarco Giovannardi}
\address{Dipartimento di Matematica e Informatica ``Ulisse Dini'', Universit\`a degli Studi di Firenze, 
viale G. Morgagni 67/a, 50134 Firenze (Italy)}
\curraddr{}
\email{gianmarco.giovannardi@unifi.it}
\author{Alessandro Goffi}
\address{Dipartimento di Matematica e Informatica ``Ulisse Dini'', Universit\`a degli Studi di Firenze, 
viale G. Morgagni 67/a, 50134 Firenze (Italy)}
\curraddr{}
\email{alessandro.goffi@unifi.it}

\subjclass[]{}
 \thanks{The authors are members of the Gruppo Nazionale per l'Analisi Matematica, la Probabilit\`a e le loro Applicazioni (GNAMPA) of the Istituto Nazionale di Alta Matematica (INdAM) and they are partially supported by INdAM-GNAMPA 2026 Projects   \emph{Parabolic equations with drift: well posedness, gradient estimates and boundary effects} and \emph{Processi di diffusione non-lineari: regolarit\`a e classificazione delle soluzioni}. The authors wish to thank the University of Tokyo for the hospitality during the workshop ``7th Italian-Japanese workshop on Geometric Properties for Parabolic and Elliptic PDEs'' held in June 2026.
 }
\date{\today}



\begin{abstract}
We explore Liouville properties for $s$-harmonic functions combining the maximum principle, $L^p$ contractivity properties and transference formulas for time-dependent equations, via new regularizing effects for the fractional heat flow. Remarkably, these smoothing estimates are independent of the dimension of the ambient space. We also address the Liouville property for solutions with growth conditions at infinity of nonlocal semilinear equations with nondecreasing nonlinearity. Its proof involves a pointwise maximum principle argument inspired by J. Serrin.
\end{abstract}

\date{\today}
\maketitle

\section{Introduction}

A classical result in the theory of harmonic functions is the Liouville property: it says that if 
\[
u\in\mathcal{F}\text{ and }-\Delta u=0\text{ in }\R^n,\ n\geq2\implies \text{ $u$ constant},
\]
where $\mathcal{F}$ is a certain class of functions, such as $L^\infty$, $L^p$, semi-bounded functions, etc. These properties can be obtained by the mean value properties of harmonic functions \cite{Nelson}, but also via more refined arguments involving the Harnack inequalities, the maximum principle and integration by parts methods \cite{PucciSerrinBook}. See also \cite{Pinsky,MortersPeres} for probabilistic proofs and connections with stochastic properties of the Brownian motion.\\

The paper is divided in two parts. The aim of the first one is to explore a more indirect argument involving the regularization properties from the initial datum of parabolic problems. To present the technique, we will focus on the fractional heat equation
\[
\partial_t u+(-\Delta)^s u=0\text{ in }\R^n\times(0,T).
\]
We will prove that for $p\in[2,\infty]$ we have for $t\in(0,T)$
\[
\|Du(\cdot,t)\|_{L^p(\R^n)}\leq \frac{ \Gamma(\frac{1}{2s})}{s \sqrt{2 \pi}   \,  t^{\frac{1}{2s}}} \|u(0)\|_{L^p(\R^n)},
\]
while for $p\in(1,2]$
\[
\|Du(\cdot,t)\|_{L^p(\R^n)}\leq \frac{\Gamma(\frac{1}{2s})}{s\sqrt{2 \pi (p-1)}   \,  t^{\frac{1}{2s}}}\|u(0)\|_{L^p(\R^n)},
\]
the latter regularizing effect being new even for the classical heat flow $s=1$. These are standard by direct calculations with the fundamental solutions, with explicit constants depending on $n$. The main peculiarity of these estimates is that they are independent of the dimension of the ambient space, and they hold in the whole space. Similar estimates in the case $s=1$ in $L^\infty$ norm appeared for periodic problems in \cite{Andrews} (see also the references therein) using multi-point maximum principles embodied in the viscosity solutions' theory. We also mention \cite{DaPrato,Hamilton} which combine the Bernstein method and the maximum principle to get the sup-norm regularizing effects with constants independent of the dimension $n$. In the case of unbounded domains and $p\geq 2$ these regularity estimates were addressed in \cite{GoffiTralli} via the adjoint-Bernstein method, while the case $p\in(1,2)$ has since then remained open. Here we cover the full regime of the Sobolev regularizing effects $W^{1,p}$ of the fractional heat flow, $p\in(1,\infty]$, combining the Bernstein trick with the Evans' adjoint method \cite{EvansARMA} (see also \cite{GG26}
for related duality methods), via a functional analytic tool involving the Bochner-Pollard subordination identity \cite{Bochner,Pollard}. The latter has been used in connection with fluid-dynamics equations, such as SQG equations \cite{DLLV1,DLLV2}.
Notice that when $s\to 0^+$ the constant  in gradient estimates behaves as $\Gamma(\frac{1}{2s}+1)$ which blows up. This is consistent with the fact that we cannot expect  regularizing effects  of the limit PDE $\partial_t u=u$ without diffusion.

 From the aforementioned estimates, we prove that any $s$-harmonic function in the whole space, $s\in(0,1)$, satisfying $u\in L^p(\R^n)$, $1<p\leq\infty$, must be a constant. This follows observing that if $u$ is a $s$-harmonic function, then it is a solution of the fractional heat flow $\partial_t \omega+(-\Delta)^s \omega=0$ with $\omega(x,0)=u(x)$. Then the regularizing effects in the long-time limit yield the Liouville property; cf. \cite[Theorem 4.9]{BL}. Remarkably, all the smoothing effects and the Liouville properties hold for any $s\in(0,1)$, being valid in the small-diffusion regime $s<\frac12$. These Liouville properties for $s$-harmonic functions or more general integro-differential operators are well-known to the experts in the community, cf. e.g. \cite{CDL,FRRO}, but they are derived here using different tools. \\

The second part concerns Liouville properties for classical sign-changing solutions of
\begin{equation*}
(-\Delta)^s u+ f(u)  =0\text{ in }\R^n,
\end{equation*}
where $f:\R \to \R$ is non-decreasing function, under the assumption that
\[
u(x)=o(|x|^{\beta}),\ \beta<2s,\text{ as }|x|\to+\infty.
\] 
To prove the nonexistence property, we exploit here a pointwise version of the maximum principle, as initiated by J. Serrin \cite{SerrinPLMS} for nonlinear Poisson equations; see also \cite{SerrinJMAA,FarinaBook,PucciSerrinBook} for quasilinear PDEs. These kind of Liouville results are close to those appeared for mean curvature problems; cf. \cite{Tkachev}. We emphasize that such qualitative properties cannot be inferred from the companion ones of the fractional Lane-Emden equation, since the nonlinearity displays the opposite monotonicity. 

\section{Preliminaries}
Let $0<s<1$ and define the fractional Laplacian by 
\begin{equation}
\label{eq:ifl}
(-\Delta)^s u(x)= C_{n,s} \text{P.V.} \int_{\R^n} \frac{u(x)-u(y)}{|x-y|^{n+2s}} dy, \quad \forall \quad x \in \R^n
\end{equation}
where $C_{n,s}>0$ is a dimensional constant and  P.V. denotes the Cauchy principal value, that is
\[
\text{P.V.} \int_{\R^n} \frac{u(x)-u(y)}{|x-y|^{n+2s}} dy= \lim_{\eps \to 0} \int_{|x-y|\ge \eps} \frac{u(x)-u(y)}{|x-y|^{n+2s}} dy.
\]
The Gagliardo semi-norm is given by 
\[
[u]_{s}= \int_{\R^n} \int_{\R^n} \frac{|u(x)-u(y)|^2}{|x-y|^{n+2s}} \ dx dy.
\]
Then we set 
\[
H^s(\R^n)=\{u \in L^2(\R^n) \ : \ [u]_s <+\infty \}.
\]
We denote by $H^{-s}(\R^n)$ the dual space of $H^s(\R^n)$. Let $f: \R \to \R$ be a continuous function, a \emph{weak solution} $u$ in $H^s (\R^n)$ of $(-\Delta)^s u=f(u)$ in $\R^n$ is given by 
\begin{equation*}
    \frac{C_{n,s}}{2}\int_{\R^n} \int_{\R^n} \frac{(u(x)-u(y))(v(x)-v(y) )}{|x-y|^{n+2s}} dx dy= \int_{\R^n}f(u(x)) v(x) dx 
\end{equation*}
for all $v \in H^s(\R^n)$. Notice that $u,v$ in  $H^s (\R^n)$ the bilinear form 
\[
E(u,v)=\int_{\R^n} \int_{\R^n} \frac{(u(x)-u(y))(v(x)-v(y))}{|x-y|^{n+2s}} dx dy
\]
is a Dirichlet form. By the $L^2$ spectral theorem and functional calculus (\cite{Yosida,FOT11}), we have that the following identity holds in the weak sense
\begin{equation}
\label{eq:flhk}
(-\Delta)^s u(x)= \frac{1}{|\Gamma(-s)|}\int_0^{+\infty} \frac{u(x)-e^{t \Delta}u(x)}{t^{1+s}}\, dt,
\end{equation}
where $e^{t\Delta} u$,  the convolution between $u$ and  the heat kernel  $ (4 \pi t)^{-\frac {n}{2}} e^{-\frac{|x|^2}{4t}}$, is  the solution of the heat equation on $\R^n$ with initial condition $u$.
Notice that, whenever
\[
\int_{\R^n} \frac{|u(x)|}{1+|x|^{n+2s}} dx < +\infty \quad \iff \quad u \in L^1_s (\R^n)
\]
and $u$ is regular enough, by 
\cite[Theorem 2]{Stinga19} or \cite[Section 5]{StingaTorrea2010} we have that \eqref{eq:flhk} holds pointwise. We refer to \cite{MR3613319} for equivalent definitions of the fractional Laplacian. 

The fractional heat equation is given by
\begin{equation}\label{s;heat}
\begin{cases}
\partial_t u+(-\Delta)^s u=0&\text{ in }\R^n\times(0,T),\\
u(x,0)=g(x)&\text{ in }\R^n,
\end{cases}
\end{equation}
with initial datum $g\in L^p(\mathbb{R}^n)$, $1\le p\le\infty$.
The solution is given by convolution with the fractional heat kernel,
\[
u(x,t)=e^{-t(-\Delta)^s}g(x)=(P_t\star g)(x),\qquad
\widehat{P_t}(\xi)=e^{-t|\xi|^{2s}} .
\]
The next proposition is a crucial step which links via functional analytic methods the heat semigroup to its fractional counterpart; cf. \cite{Pollard}, \cite[Section IX.11]{Yosida}.

\begin{prop}\label{pollard}
Let $e^{-t(-\Delta)^s}$ be the fractional heat semigroup. Then we have the following functional identity
\[
e^{-t(-\Delta)^s}=\int_0^\infty e^{\sigma t^{\frac1s}\Delta }\varphi_s(\sigma)\,d\sigma.
\]
where $\varphi_s$ is a suitable nonnegative function which satisfies the normalization property
\[
\int_0^\infty \varphi_s(\sigma)\,d\sigma=1.
\]
In particular, we have 
\[
P_t(x)=t^{-\frac{n}{2s}} P_1(t^{-\frac{1}{2s}}x).
\]
\end{prop}
Indeed,  after the change of variables $\tau=\sigma h^{\frac1s}$ we have
\[
\lim_{h \to 0^+} \frac{e^{-h(-\Delta)^s} u-u}{h}= \lim_{h \to 0^+} \int_0^{+\infty} (e^{\tau \Delta}u -u) \frac{\varphi_s(\tau h^{-\frac1s})}{h^{1+\frac1s}} \ d\tau.
\]
Since $h \to 0^+$ we have $\tau h^{-\frac1s} \to +\infty$  and by the analytic formula of $\varphi_s$ \cite[equation (4)]{Pollard} we have 
\[
\varphi_s( \sigma) = \frac{s}{\Gamma(1-s)} \sigma^{-1-s} + O(\sigma^{-1-2s}) \qquad \sigma \to + \infty.
\]
Hence by the dominate convergence theorem we get 
\[
\partial_t u = \frac{1}{|\Gamma(-s)|} \int_0^{+\infty} (e^{\tau \Delta}u -u) \frac{d\tau}{\tau^{1+s}}= -(-\Delta)^s u.
\]
By Young's inequality, for every $1\le p \le\infty$,
\[
\|u(t)\|_{L^p}\le\|g\|_{L^p}
\]
and $u\in C^\infty(\mathbb{R}^n\times(0,\infty))$. Moreover, for $t>0$,
$u(\cdot,t)\in C^\infty(\mathbb{R}^n)\cap L^1_s(\mathbb{R}^n)$, indeed,
$L^p\subset L^1_s$ for every $1\le p\le\infty$. Hence $(-\Delta)^s u(\cdot,t)$
is defined pointwise by the singular integral \eqref{eq:ifl}, that coincides pointwise with the heat kernel formula \eqref{eq:flhk}.

\section{Sobolev smoothing bounds for time-dependent equations via the adjoint-Bernstein method and the Liouville property}
Our main theorem of this section gives a regularizing effect for solutions (without one-side bounds) of the fractional heat equation
\begin{equation}\label{s;heat}
\begin{cases}
\partial_t u+(-\Delta)^s u=0&\text{ in }\R^n\times(0,T),\\
u(x,0)=g(x)&\text{ in }\R^n.
\end{cases}
\end{equation}
The main peculiarity of this result is that the constant of the estimate does not depend on the dimension of the ambient space: earlier results in $W^{1,p}$, $p\geq2$, were obtained in \cite{GoffiTralli} for the heat flow on unbounded domains, while sharper estimates for periodic problems were studied in \cite{Andrews} with a better constant of the estimate. No results of this type are available for fractional problems to our knowledge.
\begin{thm}\label{main1}
Let $u$ be a solution of \eqref{s;heat} with $s\in(0,1]$. Then
\[
\|Du(\cdot,t)\|_{L^\infty(\R^n)}\leq \frac{ \Gamma(\frac{1}{2s})}{s\sqrt{2 \pi}  t^{\frac{1}{2s}}}\|g\|_{L^\infty(\R^n)}.
\]
Moreover, for any $p\geq2$ we have
\begin{equation}
\label{eq:Dup}
\|Du(\cdot,t)\|_{L^p(\R^n)}\leq \frac{ \Gamma(\frac{1}{2s})}{s \sqrt{2 \pi}   \,  t^{\frac{1}{2s}}}\|g\|_{L^p(\R^n)},
\end{equation}
while for $1<p\leq 2$ we have
\begin{equation}\label{p<2}
\|Du(\cdot,t)\|_{L^p(\R^n)}\leq \frac{\Gamma(\frac{1}{2s})}{s\sqrt{2 \pi (p-1)} \, t^{\frac{1}{2s}}}\|g\|_{L^p(\R^n)}.
\end{equation}
\end{thm}
\begin{rem}
The Sobolev estimate \eqref{p<2} with a constant independent of the dimension $n$ is new to our knowledge, even for the heat flow $s=1$. Note that the constant of the estimate blows up as $p\to 1^+$. In fact, testing \eqref{p<2} for $s=1$ with Gaussian data in high
dimension shows that any dimension-free constant is at least
$\frac{1}{\sqrt{2e(p-1)t}}$, so the order of the rate $(p-1)^{-1/2}$ is optimal.
\end{rem}
We use the Bernstein method from a duality perspective as in \cite{GoffiTralli}, combined with certain subordination identities to transfer the smoothing bounds to the fractional setting.

\begin{proof}[Proof of Theorem \ref{main1}]
We recall that a solution of the homogeneous heat flow
\begin{equation}\label{heat}
\begin{cases}
\partial_t v-\Delta v=0&\text{ in }\R^n\times(0,T),\\
v(x,0)=g(x)&\text{ in }\R^n.
\end{cases}
\end{equation}
can be written via the Duhamel formula as $v(t)=e^{t\Delta}g$, where $e^{t\Delta}$ stands for the heat semigroup. We start by proving Sobolev smoothing estimates for \eqref{heat} and then exploit Proposition \ref{pollard} to transfer the estimates.\\

Step 1. We first prove that any solution of \eqref{heat} satisfies
\[
\|Dv(\cdot,t)\|_{L^\infty(\R^n)}\leq \frac{1}{\sqrt{2t}}\|g\|_{L^\infty(\R^n)}.
\]
and for $p\geq 2$
\[
\|Dv(\cdot,t)\|_{L^p(\R^n)}\leq \frac{1}{\sqrt{2t}}\|g\|_{L^p(\R^n)}.
\]
It is easy to check, as in \cite{GoffiTralli}, that the function $z=t|Dv|^2+Kv^2$ with $K=\frac12$ is a subsolution of the heat equation
\[
\partial_t z-\Delta z=0\text{ in }\R^n\times(0,T)
\]
via the identity
\begin{equation}\label{bochnerz}
\partial_t z-\Delta z=(1-2K)|Dv|^2-2t|D^2v|^2.
\end{equation}
We proceed by duality, introducing the adjoint variable
\begin{equation}\label{dual}
\begin{cases}
-\partial_t \rho-\Delta \rho=0&\text{ in }\R^n\times(0,\tau),\\
\rho(x,\tau)=\rho_\tau(x)&\text{ in }\R^n.
\end{cases}
\end{equation}
Here, $\rho_\tau\in L^{p'}(\R^n)$, $\rho_\tau\geq0$ and $\|\rho_\tau\|_{p'}=1$. We choose $p'\geq 1$, where $p'$ is the conjugate of $p$. We have by duality among the two equations
\begin{equation}\label{identity}
\int_{\R^n}z(\tau)\rho_\tau(x)\,dx=\int_{\R^n}z(0)\rho(x,0)\,dx.
\end{equation}
We exploit that the solution $\rho$ satisfies for $t\in[0,\tau)$ the mass conservation
\[
\|\rho(\cdot,t)\|_{L^1(\R^n)}=\|\rho_\tau(\cdot)\|_{L^1(\R^n)}
\]
and $L^{p'}$ contraction estimates
\[
\|\rho(\cdot,t)\|_{L^{p'}(\R^n)}\leq\|\rho_\tau(\cdot)\|_{L^{p'}(\R^n)},\ p'\in(1,\infty],
\]
the endpoint $p'=\infty$ being the conventional maximum principle; \cite[Remark 2.5]{GoffiTralli}. By \eqref{identity} we have
\begin{align*}
\int_{\R^n}z(\tau)\rho_\tau(x)\,dx&\leq \|z(0)\|_{L^p(\R^n)}\|\rho(0)\|_{L^{p'}(\R^n)}\\
&\leq \frac12 \|v^2(0)\|_{L^p(\R^n)}\|\rho_\tau(\cdot)\|_{L^{p'}(\R^n)}=\frac12 \|g\|^2_{L^{2p}(\R^n)}\|\rho_\tau\|_{L^{p'}(\R^n)}.
\end{align*}
Since $p\geq 1$, we have $q=2p\geq 2$. By passing to the supremum over $\rho_\tau$ we get the Sobolev estimates for $p\geq2$. To prove the complementary estimates when $1<p<2$ we use a similar argument. We set $p\in(1,2)$ and define $q=p/2\in(1/2,1)$: we first show that $(\delta+z)^{q}$ is a subcaloric function on $\R^n\times(0,T)$ for any $\delta>0$. In fact
\[
(\partial_t-\Delta)(\delta +z)^q=q (\delta +z)^{q-1}(\partial_t z-\Delta z)+q(1-q)(\delta+z)^{q-2}|Dz|^2.
\]
Recalling \eqref{bochnerz} we find
\begin{equation}\label{wq}
(\partial_t-\Delta)(\delta +z)^q=q (\delta +z)^{q-2}\{(\delta +z)[(1-2K)|Dv|^2-2t|D^2v|^2]+(1-q)|Dz|^2\}.
\end{equation}
Note now that
\[
Dz=2tD^2vDv+2KvDv\implies |Dz|\leq 2t|D^2v||Dv|+2K|v||Dv|
\]
We define the vectors in $\R^2$
\[
X=(\sqrt{2t}|D^2v|,\sqrt{2K-1}|Dv|)\text{ and }Y=(\sqrt{2t}|Dv|,\frac{2K}{\sqrt{2K-1}}|v|).
\]
and use the Cauchy-Schwarz inequality
\[
(X\cdot Y)^2\leq |X|^2|Y|^2
\]
to get
\[
(1-q)|Dz|^2\leq (2t|D^2v|^2+(2K-1)|Dv|^2)(1-q)\left(2t|Dv|^2+\frac{4K^2}{2K-1}v^2\right).
\]
In view of the range of $q$, we have
\[
(1-q)(2t|Dv|^2+\frac{4K^2}{2K-1}v^2)\leq t|Dv|^2+Kv^2=z
\]
provided that
\[
2(1-q)< 1\implies 2-p< 1
\]
and
\[
(1-q)\frac{4K^2}{2K-1}\leq K\implies \frac{(2-p)2K}{2K-1}\leq 1\implies K\geq \frac{1}{2(p-1)}.
\]
We then choose $K=\frac{1}{2(p-1)}$. Back to \eqref{wq}, we have
\[
(\partial_t-\Delta)(\delta+z)^q\leq q (\delta +z)^{q-2}\{(\delta+z)[(1-2K)|Dv|^2-2t|D^2v|^2]+[2t|D^2v|^2+(2K-1)|Dv|^2](\delta +z)\}=0.
\]
Then $(\delta+z)^{q}$ is subcaloric, and so is
$W_{\delta}:=(\delta+z)^q-\delta^q$, since $\delta^q$ is constant.
Moreover, by the subadditivity of $\tau\mapsto\tau^q$,
\[
W_\delta\le z^q\le t^{\frac p2}|Dv|^p+K^{\frac p2}|v|^p ,
\]
so $W_\delta(t)\in L^1(\R^n)$ for every $t\ge0$, because
$v(t),Dv(t)\in L^p(\R^n)$ by Young's inequality and $z(0)^q=K^{\frac p2}|g|^p$.
We proceed by duality, choosing $\rho_\tau\equiv1$. Using the maximum
principle for the dual problem, we get
\[
\int_{\R^n}W_{\delta}(\tau)\,dx\leq \|W_{\delta}(0)\|_{L^1(\R^n)}\|\rho(0)\|_{L^\infty(\R^n)}
\le\|z^q(0)\|_{L^1(\R^n)}= K^{\frac p2}\|g\|^{p}_{L^p(\R^n)} .
\]
Since $W_\delta\uparrow z^q$ as $\delta\downarrow0$, by monotone convergence we get
\[
\int_{\R^n}z^q(\tau)\,dx \leq K^{\frac p2}\|g\|^{p}_{L^p(\R^n)}.
\]
Noting that
\[
\int_{\R^n}|z(\tau)|^q\,dx\geq \tau^\frac{p}{2}\|Dv(\cdot,\tau)\|_{L^p(\R^n)}^{p}
\]
and recalling that $K=\frac{1}{2(p-1)}$, we conclude
\[
\|Dv(\cdot,\tau)\|_{L^p(\R^n)}\leq \frac{1}{\sqrt{2(p-1)\tau}}\|g\|_{L^p(\R^n)}.
\]

Step 2 (Transference argument) We now exploit the Bochner-Pollard subordination identity in Proposition \ref{pollard}. We have obtained for $p\in[2,\infty]$ the bounds
\[
\|e^{t\Delta}g\|_{W^{1,p}(\R^n)}\leq \frac{1}{\sqrt{2t}}\|g\|_{L^p(\R^n)}.
\]
Then, for $p\in[2,\infty]$ we have
\begin{align*}
\|u(t)\|_{W^{1,p}(\R^n)}&=\|e^{-t(-\Delta)^s}g\|_{W^{1,p}(\R^n)}  \leq \int_0^\infty \|e^{\sigma t^{\frac1s}\Delta }g\|_{W^{1,p}(\R^n)}\varphi_s(\sigma)\,d\sigma \\&=\int_0^\infty \|e^{\tau \Delta }g\|_{W^{1,p}(\R^n)}\varphi_s \left(\frac{\tau}{t^{\frac1s}}\right)\, \frac{d\tau}{t^{\frac1s}} \\
& \leq \frac{1}{\sqrt{2} t^{\frac{1}{s}}} \|g\|_{L^p(\R^n)}\int_0^\infty \varphi_s  \left(\frac{\tau}{t^{\frac1s}}\right) \, \frac{d\tau}{\sqrt{\tau}}  =\frac{1}{\sqrt{2} t^{\frac{1}{2s}}} \|g\|_{L^p(\R^n)} \int_0^{+\infty} \frac{\varphi_s(\mu)}{\sqrt{\mu}} d \mu\\
& = \frac{M_s}{\sqrt{2} t^{\frac{1}{2s}}}\|g\|_{L^p(\R^n)},
\end{align*}
where 
\[
M_s= \int_0^{+\infty} \mu^{-\frac12} {\varphi_s(\mu)} d \mu.
\]
Since we have 
\[
\mu^{-r}= \frac{1}{\Gamma(r)} \int_{0}^{+\infty} \lambda^{r-1} e^{-\mu \lambda} d \lambda,
\]
combining Fubini-Tonelli, \cite{Pollard} and the definition of the $\Gamma$-function, we obtain 
\begin{align*}
M_s&=\frac{1}{\Gamma(\frac12)}\int_0^{+\infty} \int_0^{+\infty}   \lambda^{\frac12-1} e^{-\mu \lambda} \varphi_s(\mu)  d \lambda d \mu=\frac{1}{\Gamma(\frac12)} \int_0^{+\infty} \lambda^{\frac12-1} e^{-\lambda^s} d \lambda= \frac{\Gamma(\frac{1}{2s})}{s \Gamma(\frac12)}= \frac{\Gamma(\frac{1}{2s})}{s \sqrt{\pi}}.
\end{align*}
Hence we get \eqref{eq:Dup}.  A similar argument gives
\[
\|e^{-t(-\Delta)^s}g\|_{W^{1,p}(\R^n)}\leq \frac{M_s}{\sqrt{2(p-1)}t^{\frac{1}{2s}}}\|g\|_{L^p(\R^n)}
\]
and we get \eqref{p<2}.
\end{proof}

The next property is a corollary of the regularizing effects for the time-dependent problem. Here we use the idea that the Liouville property for bounded harmonic functions $u$ can be obtained from the regularizing effect of the parabolic problem
\[
\begin{cases}
\partial_t \omega-\Delta \omega=0\\
\omega(x,0)=u(x)
\end{cases}
\]
given by
\[
\|D\omega(t)\|_{L^\infty(\R^n)}\lesssim\frac{1}{\sqrt{t}}\|u\|_{L^\infty(\R^n)}
\]
in the long-time regime $t\to+\infty$. We mention \cite[Theorem 2.4.9]{FRRO}, where the nonexistence property was derived via H\"older bounds for integro-differential operators.
\begin{cor}
\label{cor:Liouville}
Any continuous bounded weak solution of $(-\Delta)^s u=0$ in $\R^n$ must be constant. Similarly, any $s$-harmonic function in the whole space which belongs to $L^p(\R^n) \cap C(\R^n)$, $1<p<\infty$, must be a constant.
\end{cor}

\begin{proof}
Since $\omega(x,t)=u(x)$ is a solution of \eqref{s;heat} with initial data $\omega(0,x)=u(x)$ by Theorem  \ref{main1} we obtain 
\[
\|Du(\cdot)\|_{L^\infty(\R^n)}= \|D\omega(\cdot,t)\|_{L^\infty(\R^n)} \leq  \frac{ \Gamma(\frac{1}{2s})}{s\sqrt{2 \pi}  t^{\frac{1}{2s}}}\|u\|_{L^\infty(\R^n)}.
\]
If $u \in L^{\infty}(\R^n)$, letting $t \to + \infty$ we obtain $Du=0$ a.e. in $\R^n$ then there exist $c \in \R$ such that $u=c$ a.e. in $\R^n$. Since $u$ is continuous then $u$ is constant in $\R^n$. Similarly, if $u \in L^p(\R^n)$ letting $t \to +\infty$ in \eqref{eq:Dup} and \eqref{p<2} we obtain $Du=0$ a.e. in $\R^n$. Since $u$ is continuous we obtain that $u$ is constant. 
\end{proof}

\begin{rem}
Recall that the Liouville result holds for merely semibounded functions \cite{CDL}. Moreover, one can prove via the Bernstein method higher order regularization effects in Sobolev spaces $W^{k,p}(\R^n)$ (see e.g. \cite{Bando,LorenziSNS} for $W^{k,\infty}$ smoothing bounds) and prove polynomial Liouville properties.
\end{rem}

\section{Liouville theorems for nonlocal semilinear PDEs}
This section is devoted to semilinear problems with nondecreasing nonlinearities. Our main nonexistence result is the following:

\begin{thm}\label{main2}
Let $s\in(0,1)$ and let $f:\mathbb R\to\mathbb R$ be continuous,
non-decreasing and not identically zero. Let
$u\in C^{1,1}_{\rm loc}(\mathbb R^n)$ be a classical solution of
\[
(-\Delta)^s u+f(u)=0\quad\text{in }\mathbb R^n,\ n\geq2,
\]
and assume that there exists $\beta\in(0,2s)$ such that
$u(x)=o(|x|^\beta)$ as $|x|\to\infty$.
Then $u$ is constant and $f(u)\equiv0$. If $f$ has no zeros, no such
solution exists.
\end{thm}

We start with a preliminary lemma which determines the growth condition in Theorem \ref{main2}:

\begin{lemma}\label{lem:barrier}
Let $s\in(0,1)$, $0<\beta<2s$ and $w(x)=(1+|x|^2)^{\beta/2}$. Then
$w\in C^\infty(\mathbb R^n)\cap L^1_s(\mathbb R^n)$ and
\[
|(-\Delta)^s w(x)|\le M_{n,s}:=\frac{C_{n,s}}{2}\,|\mathbb S^{n-1}|
\left(\frac{\beta}{2-2s}+\frac{2}{2s-\beta}\right)
\qquad\text{for all }x\in\mathbb R^n .
\]
\end{lemma}

\begin{proof}
Since $w(x)\sim|x|^\beta$ as $|x|\to+\infty$ and $\beta<2s$, we have $w\in L^1_s(\R^n)$. For
$v\in C^{1,1}_{\rm loc}\cap L^1_s$ the principal value in \eqref{eq:ifl}
can be written with second differences (see e.g. \cite[Lemma 3.2]{DPV}):
\[
(-\Delta)^s v(x)=\frac{C_{n,s}}{2}\int_{\mathbb R^n}\frac{\delta_y v(x)}{|y|^{n+2s}}\,dy,
\qquad \delta_y v(x)=2v(x)-v(x+y)-v(x-y).
\]
Here we split 
\[
(-\Delta)^s w(x)=\frac{C_{n,s}}{2} \left( \int_{|y|<1}\frac{\delta_y w(x)}{|y|^{n+2s}}\,dy+  \int_{|y|>1}\frac{\delta_y w(x)}{|y|^{n+2s}}\,dy\right)=\frac{C_{n,s}}{2} (A+B).
\]
We first bound $A$. We have
\[
D^2w(x)=\beta(1+|x|^2)^{\frac\beta2-1}\Big(I_n+(\beta-2)\tfrac{x\otimes x}{1+|x|^2}\Big).
\]
By \cite[Lemma 2.1]{Leoni} its eigenvalues are $\beta(1+r^2)^{\frac\beta2-1}$ and
$\beta(1+r^2)^{\frac\beta2-2}\big(1+(\beta-1)r^2\big)$, with $r=|x|$.
Since $\beta<2$ and $|1+(\beta-1)r^2|\le 1+r^2$, we have $\|D^2w\|_\infty\le\beta$. Taylor's formula
\[
\delta_y w(x)=-\int_0^1(1-t)\big[D^2w(x+ty)+D^2w(x-ty)\big]y\cdot y\,dt
\]
gives $|\delta_y w(x)|\le\beta|y|^2$. Hence 
\[
|A| \le \beta \int_{|y|<1} \frac{1}{|y|^{n+2s-2}} dy= \beta \frac{|\mathbb S^{n-1}|}{2(1-s)}.
\]

Now we bound $B$.   The map $t\mapsto t^{\beta/2}$ is
concave and subadditive on $[0,\infty)$, and
$|x+y|^2+|x-y|^2=2|x|^2+2|y|^2$. Therefore 
\[
w(x+y)+w(x-y)\le2 \big(1+|x|^2+|y|^2\big)^{\beta/2}\le2w(x)+2|y|^\beta ,
\]
that is, $\delta_y w(x)\ge-2|y|^\beta$.

If $\beta\ge1$, both eigenvalues of
$D^2w$ are nonnegative, so $w$ is convex and $\delta_y w(x)\le0$.
If $\beta<1$, then $w$ is globally $\beta$-H\"older with constant $1$.
Indeed, $|t^\beta-\tau^\beta|\le|t-\tau|^\beta$ for $t,\tau\ge0$, and
$\big|\sqrt{1+|a|^2}-\sqrt{1+|b|^2}\big|\le|a-b|$. Hence
$\delta_y w(x)=\big(w(x)-w(x+y)\big)+\big(w(x)-w(x-y)\big)\le2|y|^\beta$.
Hence we have 
\[
|B| \le 2 \int_{|y|>1}\frac{1}{|y|^{n+2s- \beta}}\,dy= \frac{2|\mathbb S^{n-1}| }{2s-\beta}.
\]
\end{proof}

\begin{proof}[Proof of Theorem~\ref{main2}]
 Let $w$ and $M_{n,s}$ be as in Lemma~\ref{lem:barrier}. Fix $x_0\in\mathbb R^n$
and $\varepsilon>0$.

\emph{Step 1.} Let
$v_+(x)=u(x)-u(x_0)+2\varepsilon-\varepsilon w(x-x_0)$.
Then $v_+(x_0)=\varepsilon>0$. Since $u=o(|x|^\beta)$ and
$w(x-x_0)\ge|x-x_0|^\beta$, we have $v_+(x)\to-\infty$ as $|x|\to\infty$.
Hence $v_+$ attains a positive maximum at some $y_0$. Because
$v_+\in C^{1,1}_{\rm loc}\cap L^1_s$ and $y_0$ is a maximum point, we have
\[
(-\Delta)^s v_+(y_0)= C_{n,s}\int_{\R^n} \frac{v_+(y_0)-v_+(y)}{|y_0-y|^{n+2s}} dy \ge 0.
\]
 By linearity, translation invariance and Lemma~\ref{lem:barrier},
\[
(-\Delta)^s u(y_0)\ge\varepsilon\,(-\Delta)^s w(y_0-x_0)\ge-\varepsilon M_{n,s} .
\]
Since $v_+(y_0)>0$ and $w\ge0$ we have 
\[
u(y_0)\ge u(x_0)-2 \eps.
\]
Therefore, since $f$ is non-decreasing and using the equation, we have 
\[
f(u(x_0)-2 \eps) \le f(u(y_0))=-(-\Delta)^s u(y_0)\le \eps M_{n,s}.
\]
Letting $\varepsilon\to0$ gives $f(u(x_0))\le0$.

\emph{Step 2.} Let
$v_-(x)=u(x)-u(x_0)-2\varepsilon+\varepsilon w(x-x_0)$.
Then $v_-(x_0)=-\varepsilon<0$ and $v_-\to+\infty$ at infinity, so $v_-$
attains a negative minimum at some $y_0$, where $(-\Delta)^s v_-(y_0)\le0$.
Hence
\[
(-\Delta)^s u(y_0)\le-\varepsilon\,(-\Delta)^s w(y_0-x_0)\le\varepsilon M_{n,s} .
\]
Moreover $u(y_0)<u(x_0)+2\varepsilon$, so
$f(u(x_0)+2\varepsilon)\ge f(u(y_0))\ge-\varepsilon M_{n,s}$. Letting
$\varepsilon\to0$ gives $f(u(x_0))\ge0$.

\emph{Step 3.} Since $x_0$ is arbitrary, $f(u)\equiv0$. Hence
$(-\Delta)^s u=0$ in $\mathbb R^n$ and $u(\mathbb R^n)\subset Z:=f^{-1}(0)$,
which is a closed interval because $f$ is continuous and non-decreasing.
Since $f\not\equiv0$, there are three cases. If $Z=\emptyset$, no solution
exists. If $Z$ is bounded, then $u\in L^\infty$ and $u$ is constant by
Corollary~\ref{cor:Liouville}. If $Z$ is a closed half-line, then $u$ is
bounded from one side, and $u$ is constant by the Liouville theorem for
semibounded $s$-harmonic functions \cite[Theorem 1.2]{CDL} with $\gamma=0$.

\end{proof}

\begin{rem}
Since the above approach is based on the maximum principle, one can downgrade the classical regularity of $u$ to the mere continuity and consider (continuous) viscosity solutions. The proof relies on the use of touching functions from above and below.
\end{rem}

\begin{rem}
The assumption $f\not\equiv0$ cannot be dropped in general. If $f\equiv0$
and $\beta\le1$, then $\liminf_{|x|\to\infty}u(x)/|x|^\beta=0$, and $u$ is
constant by \cite[Theorem 1.2]{CDL} with $\gamma=\beta$.
However, if $s>1/2$ and $1<\beta<2s$, the function $u(x)=x_1$ belongs to
$L^1_s$, is $s$-harmonic (its second differences vanish identically) and
satisfies $u=o(|x|^\beta)$ as $|x|\to+\infty$, but it is not constant.
\end{rem}

%\bibliography{liouvillebiblio}
%\bibliographystyle{alpha}

\end{document}